\documentclass[11pt,a4paper]{article}
\usepackage[british]{babel}
\usepackage[T1]{fontenc}
\usepackage{lmodern}
\usepackage[margin=25mm]{geometry}
\usepackage{amsmath,amssymb,amsthm,mathtools,dsfont}
\usepackage{authblk,booktabs,microtype,cite}
\usepackage[hidelinks]{hyperref}
\newcommand{\bb}{\begin{equation}\begin{aligned}}
\newcommand{\ee}{\end{aligned}\end{equation}}
\newcommand{\EE}{\mathds{E}}
\newcommand{\PP}{\mathds{P}}
\newcommand{\one}{\mathds{1}}
\newtheorem{thm}{Theorem}
\newtheorem{lemma}{Lemma}
\hypersetup{pdftitle={Trifferent codes have exponential growth strictly below 3/2},pdfauthor={Filippo Girardi, Stefano Della Fiore, Ludovico Lami, Marco Dalai}}
\allowdisplaybreaks[2]
\begin{document}

\title{Trifferent codes have exponential growth strictly below $3/2$}
\author[1]{Filippo Girardi\thanks{\texttt{filippo.girardi@sns.it}}}
\author[2]{Stefano Della Fiore\thanks{\texttt{stefano.dellafiore@unibs.it}}}
\author[1]{Ludovico Lami\thanks{\texttt{ludovico.lami@sns.it}}}
\author[2]{Marco Dalai\thanks{\texttt{marco.dalai@unibs.it}}}
\affil[1]{Scuola Normale Superiore, Piazza dei Cavalieri 7, 56126 Pisa, Italy}
\affil[2]{Department of Information Engineering, University of Brescia, Brescia, Italy}
\date{}
\setcounter{Maxaffil}{0}
\renewcommand\Affilfont{\itshape\small}
\renewcommand\Authfont{\normalsize}
\maketitle
\vspace{-1.5em}

\begin{abstract}
A ternary code is trifferent if any three distinct words take all three values in some coordinate.
We give a self-contained proof that the exponential growth factor of such codes is strictly less than $3/2$, improving the classical upper bound on their asymptotic rate.
Random restrictions control the distribution of pairwise distances, while an embedding into a binary vector space and a fourth-moment estimate yield cancellation in sums over triples signed according to the parity of the number of trifferent coordinates.
A sum of squares and a polynomial of sublinear degree then give the strict inequality.
The same argument also yields an explicit exponential improvement.
\end{abstract}

\section{Introduction}

A code $C\subseteq\{0,1,2\}^n$ is called \emph{trifferent} if, for any three distinct words $x,y,z\in C$, there exists a coordinate $i\in[n]\coloneqq\{1,\ldots,n\}$ such that $x_i,y_i,z_i$ are pairwise distinct. We call such a coordinate \emph{trifferent} for the triple. We denote by $T(n)$ the maximum cardinality of a trifferent code of length $n$ and write
\[
 R_3\coloneqq\limsup_{n\to\infty}\frac{1}{n}\log_2 T(n)
\]
for its asymptotic rate. For a nonempty trifferent code $C$ of length $n$, we write $M=|C|$ and $\mu=M(2/3)^n$ for its size and its normalised size, respectively.

Trifferent codes are perfect $3$-hash codes, the ternary case of the separating systems and families of perfect hash functions studied by Fredman and Koml\'os~\cite{FK}, K\"orner~\cite{Korner}, and K\"orner and Marton~\cite{KM}; see also K\"orner and Simonyi~\cite{KS}. The problem of determining $R_3$ lies at the intersection of extremal combinatorics and zero-error information theory; see also K\"orner's 2014 Shannon Lecture, \emph{On the Mathematics of Distinguishable Difference}~\cite{KornerLecture}.

The classical box argument gives
\begin{equation}\label{intro:box}
 T(n)\leq 2\left(\frac32\right)^n.
\end{equation}
Indeed, each product of two-element subsets of the ternary alphabet contains at most two words of a trifferent code, and every word belongs to $2^n$ of the $3^n$ such products. In particular, $\mu\leq2$. This bound also follows from the list-decoding formulation of Elias~\cite{Elias}. Exact values and improved finite-length bounds were studied by Della Fiore, Gnutti and Polak~\cite{DFGP} and Kurz~\cite{Kurz}. Bhandari and Khetan improved the box bound to $T(n)=O(n^{-2/5}(3/2)^n)$~\cite{BK2025} and subsequently to $T(n)=O(n^{-1/2}(3/2)^n)$~\cite{BK}. These improvements do not change the exponential rate. Costa and Dalai~\cite{CD} established a gap in the asymptotic slice rank of tensors, providing evidence for limitations of the direct application of the slice-rank method to trifference. On the lower-bound side, K\"orner and Marton~\cite{KM} obtained the exponential base $(9/5)^{1/4}$. Yuan and Zhu~\cite{YZ} recently improved this bound via non-perfect hashing, and Bhandari and Khetan~\cite{BK} subsequently obtained the exponential base $1.162579$. For linear trifferent codes, strict exponential improvements on the box bound have been established in~\cite{PZ,BDGP,DFD}.

In this paper we show that a strict exponential improvement holds without any linearity assumption.

\begin{thm}\label{main_thm}
The maximal size of a ternary trifferent code satisfies
\[
 \limsup_{n\to\infty} T(n)^{1/n}<\frac32.
\]
\end{thm}

The proof is given in Section~\ref{sec:qualitative}. Its starting point is that random restrictions give both upper and lower bounds on weighted sums over pairs of codewords. To exploit the condition on triples, we identify the ternary alphabet with the nonzero elements of $\mathbb F_2^2$. Under this identification, the sum of two distinct codewords determines the unordered pair uniquely: the code is a Sidon set (see, e.g.,~\cite{CP} for connections between Sidon sets and codes). A fourth-moment estimate then yields cancellation in a sum over triples, signed according to the parity of the number of trifferent coordinates. We transfer this estimate to a polynomial whose coefficients are non-negative. A second polynomial allows us to isolate its constant coefficient and derive a contradiction if the rate is $\log_2(3/2)$.

The following quantitative bound is proved in Section~\ref{sec:explicit}.

\begin{thm}\label{thm:explicit}
For all sufficiently large $n$,
\[
 T(n)\leq \left(\frac32\right)^n\exp(-10^{-10}n).
\]
In particular, $R_3\leq\log_2(3/2)-10^{-10}/\ln 2$.
\end{thm}

For the proof of Theorem~\ref{thm:explicit}, see Section \ref{sec:explicit}. The constant is not optimised.\footnote{A refinement of our approach yields
the stronger bound $T(n)\leq (3/2)^n\exp(-0.000042831n)$
for all sufficiently large $n$. We omit the proof here,
as it requires considerably more involved arguments.}

\section*{AI disclosure}
The authors had been working on the trifference problem for some time, also with AI assistance. While we contributed some of the underlying ideas, most of the proof was developed by GPT-6.3 Astra, and we claim little credit for the breakthrough itself. Given the significance of the result, we have decided to communicate it while continuing to work towards a definitive version of the manuscript. We believe that the profound transformation brought about by AI calls upon the scientific community to reconsider how research findings are communicated and attributed, and to actively reflect on how this affects the future of research and of generations of researchers to come.

\section{Proof of Theorem~\ref{main_thm}}\label{sec:qualitative}

We first derive two estimates on the pairwise Hamming distances of a trifferent code. To take advantage of the condition on triples of words, we then embed the ternary alphabet into a binary vector space and obtain a further estimate on a signed sum over triples. Finally, we combine these estimates by constructing a polynomial whose coefficients are non-negative but whose constant coefficient, under the assumption that the bound fails, would have to be simultaneously large and small. Throughout the proof we write $d(x,y)$ for the Hamming distance and $r(x,y,z)$ for the number of coordinates in which $x_i,y_i,z_i$ are all distinct. Sums over pairs and triples are ordered unless otherwise specified; logarithms other than $\log_2$ are natural.

\subsection{Random selection of codewords}\label{sec:restriction}

We begin with two estimates on the distance distribution. The first provides both upper and lower bounds for a family of distance weights; the second will be used in the application of H\"older's inequality.

\begin{lemma}[Distance estimates]\label{lem:distances}
Let $C\subseteq\{0,1,2\}^n$ be a nonempty trifferent code, with $M=|C|$ and $\mu=M(2/3)^n$. For every $p\in[0,1]$,
\[
 \mu(1+p/2)^n\leq \frac1M\sum_{x,y\in C}\left(\frac{1+p}{2}\right)^{d(x,y)}\leq 2(1+p/2)^n.
\]
Moreover,
\[
 \sum_{\substack{x,y\in C\\x\neq y}}2^{-4d(x,y)/3}\leq 2(1+2^{-4/3})^n.
\]
\end{lemma}

\begin{proof}
We consider a random procedure by which we select a subset of its words. Fix a set $I\subseteq[n]$ of coordinates that we leave free. In each of the remaining coordinates, independently and uniformly at random we choose one of the three letters and forbid it. We then discard every word of $C$ that contains a forbidden letter in at least one coordinate. Let $H$ be the number of words that survive this procedure. Since each word survives with probability $(2/3)^{n - |I|}$, by summing over the words of $C$ we obtain
\bb
\EE[H\mid I] = |C|\left(\frac{2}{3}\right)^{n - |I|}\, .
\label{first_moment}
\ee

If $I=\varnothing$, at most two words can survive: any three surviving words would take at most two values in every coordinate, contrary to the definition of a trifferent code. Taking the expectation in this special case, we recover Elias' bound
\bb
|C| \leq 2\left(\frac{3}{2}\right)^n\, .
\label{elias_bound}
\ee
For arbitrary $I$, if at least three words survive, their projections onto the coordinates in $I$ must still form a trifferent code. Indeed, any three surviving words must be separated in a coordinate belonging to $I$, since in all other coordinates only two letters are allowed. For the same reason, no two of the surviving words can have the same projection onto $I$. We can thus apply~\eqref{elias_bound} to the projected code to deduce that
\bb
H \leq 2\left(\frac{3}{2}\right)^{|I|}\, .
\label{survivors_bound}
\ee
This inequality also holds if fewer than three words survive.

\paragraph{Estimating the second moment.} We now choose $I$ at random as well, including each coordinate in $I$ independently with probability $p\in[0,1]$. Whereas the first moment of $H$ only depends on the cardinality of $C$, its second moment contains information about the distances between the codewords. Indeed, by expanding $H^2$ as a sum over ordered pairs of words, we obtain
\bb
\EE\left[\left(\frac{3}{2}\right)^{n - |I|}H^2\right] = \sum_{x,y\in C}\left(\frac{1 + p}{2}\right)^{d(x,y)}\, .
\label{second_moment}
\ee
To see this, fix $x,y\in C$ and consider their contribution to the expectation coordinate by coordinate. In a free coordinate both words survive automatically, and the factor $(3/2)^{n - |I|}$ contributes a factor of $1$. In a non-free coordinate it contributes a factor of $3/2$, while the probability that both words survive is $2/3$ if $x_i=y_i$, and $1/3$ otherwise. Thus, after averaging over whether the coordinate is free, the contribution of that coordinate is
\bb
\begin{cases}
p + (1 - p)\frac{3}{2}\frac{2}{3} = 1 & \text{if } x_i=y_i\, ,\\[2pt]
p + (1 - p)\frac{3}{2}\frac{1}{3} = \frac{1 + p}{2} & \text{if } x_i\neq y_i\, .
\end{cases}
\ee
By independence across coordinates we obtain~\eqref{second_moment}.

On the other hand, by Jensen's inequality and~\eqref{survivors_bound}, for any fixed $I$ we have
\bb
\EE[H\mid I]^2 \leq \EE[H^2\mid I] \leq 2\left(\frac{3}{2}\right)^{|I|}\EE[H\mid I]\, .
\ee
By substituting~\eqref{first_moment} and dividing all three terms by $\EE[H\mid I] = |C|(2/3)^{n - |I|}$, we deduce that
\bb
|C|\left(\frac{2}{3}\right)^{n - |I|} &\leq \frac{1}{|C|}\left(\frac{3}{2}\right)^{n - |I|}\EE[H^2\mid I]\leq 2\left(\frac{3}{2}\right)^{|I|}\, .
\ee
Since $|I|$ is binomially distributed with parameters $n$ and $p$, we have
\bb
\EE\left[\left(\frac{3}{2}\right)^{|I|}\right] &= \prod_{i=1}^n \EE\left[\left(\frac{3}{2}\right)^{\one_{\{i\in I\}}}\right]= \left(1 + \frac{p}{2}\right)^n\, .
\ee
Taking the expectation over $I$ and using~\eqref{second_moment}, we arrive at
\bb
|C|\left(\frac{2}{3}\right)^n\left(1 + \frac{p}{2}\right)^n &\leq \frac{1}{|C|}\sum_{x,y\in C}\left(\frac{1 + p}{2}\right)^{d(x,y)}\leq 2\left(1 + \frac{p}{2}\right)^n\, .
\label{distance_bound}
\ee
In particular, setting $p=0$ and subtracting the contribution of the diagonal terms $x=y$ from the upper bound, we obtain
\bb
\sum_{\substack{x,y\in C\\x\neq y}}2^{-d(x,y)} \leq |C|\, .
\label{distance_zero}
\ee

For small $p$, it is convenient to write $p=e^t-1$, with $0\leq t\leq\ln 2$. Upon dividing all three terms of~\eqref{distance_bound} by $e^{nt/2}$ and isolating the diagonal terms, we obtain
\bb
|C|\left(\frac{2}{3}\right)^n\cosh(t/2)^n &\leq e^{-nt/2} + \frac{1}{|C|}\sum_{\substack{x,y\in C\\x\neq y}}2^{-d(x,y)}e^{t(d(x,y) - n/2)}\leq 2\cosh(t/2)^n\, .
\label{centred_distance}
\ee
The advantage of this parametrisation is that $\ln\cosh(t/2)=O(t^2)$ as $t\to 0^+$, whereas the diagonal term $e^{-nt/2}$ decreases exponentially in $nt$. We will exploit this difference in Section~\ref{sec:polynomial}.

\paragraph{Counting pairs with identical projections.} We can obtain another estimate on the pairwise distances using the same random selection procedure. This time we count only pairs of distinct surviving words that coincide on the set $I$ of free coordinates. If two such words $x,y$ exist, then no third word $z$ can survive: on $I$ the two words $x,y$ coincide, whereas outside $I$ all surviving words take at most two values. There could therefore be no coordinate separating $x,y,z$. Thus the number of ordered pairs of distinct surviving words whose projections onto $I$ coincide is either zero or two, and in particular
\bb
\sum_{\substack{x,y\in C\\x\neq y}}\one_{\{x,y\text{ survive},\ x_I=y_I\}} \leq 2\, .
\ee

For a given pair $x,y$, the probability that both words survive and agree on the free coordinates is again a product of coordinatewise probabilities. If $x_i=y_i$, both words survive and agree in coordinate $i$ with probability $p + (1 - p)2/3=(2 + p)/3$. If $x_i\neq y_i$, the coordinate must not be free and both words must survive the choice of the forbidden letter, an event with probability $(1 - p)/3$. Hence
\bb
\PP(x,y\text{ survive},\ x_I=y_I) &= \left(\frac{2 + p}{3}\right)^{n - d(x,y)}\left(\frac{1 - p}{3}\right)^{d(x,y)}= \left(\frac{2 + p}{3}\right)^n\left(\frac{1 - p}{2 + p}\right)^{d(x,y)}\, .
\ee
By taking the expectation of the bound on the number of pairs, we conclude that
\bb
\sum_{\substack{x,y\in C\\x\neq y}}\left(\frac{1 - p}{2 + p}\right)^{d(x,y)} \leq 2\left(\frac{3}{2 + p}\right)^n\, .
\ee
For the application of H\"older's inequality, we take conjugate exponents $4/3$ and $4$. Choosing $p\in[0,1]$ such that $(1 - p)/(2 + p)=2^{-4/3}$, and noting that $3/(2 + p)=1 + (1 - p)/(2 + p)$, we obtain
\bb
\sum_{\substack{x,y\in C\\x\neq y}}2^{-4d(x,y)/3} \leq 2\left(1 + 2^{-4/3}\right)^n\, .
\label{holder_distance}
\ee
This concludes the proof.
\end{proof}

\subsection{Cancellation of signs}\label{sec:signs}

We now derive an estimate on a sum over triples, in which we assign a sign to each triple according to the parity of the number of trifferent coordinates.

\begin{lemma}[Cancellation over triples]\label{lem:cancellation}
Let $C\subseteq\{0,1,2\}^n$ be trifferent. For any families of real numbers $(a_x)_{x\in C}$ and $(c_{yz})_{y,z\in C}$ of absolute value at most one,
\bb
\Big|\sum_{\substack{x,y,z\in C\\{\rm distinct}}}a_x c_{yz}\,2^{-d(y,z)}(-1)^{r(x,y,z)}\Big| \leq 10\lambda^n\, ,
\label{sign_bound}
\ee
where
\bb
\lambda \coloneqq \left[9\left(1 + 2^{-4/3}\right)^3\right]^{1/4} < \left(\frac{3}{2}\right)^2\, .
\label{lambda}
\ee
\end{lemma}

The strict inequality in~\eqref{lambda} will be essential in Section~\ref{sec:polynomial}. The proof of Lemma~\ref{lem:cancellation} rests on the following elementary property of trifferent codes.

\paragraph{A binary representation.}

\begin{quote}
\small
\emph{``Well, Papa, can you multiply triplets?''}\\
\emph{``No, I can only add and subtract them.''}
\par\hfill W.~R. Hamilton, letter to his son Archibald, 5 August 1865~\cite{Hamilton1865}.
\medskip\par
\emph{``And here there dawned on me the notion that we must admit, in some sense, a fourth dimension of space for the purpose of calculating with triplets;\,\ldots''}
\par\hfill W.~R. Hamilton, letter to J.~T. Graves, 17 October 1843~\cite{Hamilton1844}.
\end{quote}
\noindent
 Identify the three letters of our alphabet with the three nonzero vectors in $\mathbb{F}_2^2$:
\bb
0 \longleftrightarrow \begin{pmatrix}1\\0\end{pmatrix},\qquad 1 \longleftrightarrow \begin{pmatrix}0\\1\end{pmatrix},\qquad 2 \longleftrightarrow \begin{pmatrix}1\\1\end{pmatrix}.
\ee
We can then view $C$ as a subset of $\mathbb{F}_2^{2n}$. The useful property of this identification is that the sum of the three distinct letters is zero.

\begin{lemma}[Sidon property]\label{lem:sidon}
Under this identification, the sum of two distinct words of a trifferent code determines the unordered pair uniquely.
\end{lemma}
\begin{proof}
Suppose that $x+y=z+w$ with $x\neq y$ and $z\neq w$. If the two pairs have a word in common, they necessarily coincide. Otherwise all four words are distinct, so there exists a coordinate $i$ in which $x_i,y_i,z_i$ are all distinct. But then $w_i=x_i+y_i+z_i=0$ in $\mathbb{F}_2^2$, which is impossible since the zero vector is not a letter of the alphabet.
\end{proof}

\begin{proof}[Proof of Lemma~\ref{lem:cancellation}]
If $C$ is empty, the bound is immediate. Otherwise, for $u,v\in\mathbb{F}_2^{2n}$, define the bilinear form
\bb
{}[u,v] \coloneqq \sum_{i=1}^n\det(u_i,v_i)\quad\text{in }\mathbb{F}_2\, ,
\label{bilinear_form}
\ee
where $u_i,v_i\in\mathbb{F}_2^2$. The determinant of two nonzero vectors in $\mathbb{F}_2^2$ is zero if they coincide and one otherwise, so for $x,y\in C$ we have $[x,y]=d(x,y)\bmod 2$. Moreover, in any coordinate there are either zero, two, or three pairwise disagreements among three letters, and the last case occurs precisely when the three letters are distinct. Consequently, by bilinearity,
\bb
r(x,y,z) &\equiv d(x,y) + d(x,z) + d(y,z)\pmod{2}\\
&\equiv [x,y + z] + [y,z]\pmod{2}\, .
\label{parity_identity}
\ee
By~\eqref{parity_identity}, the sum over $x$ in~\eqref{sign_bound} can be estimated using the following fourth moment.

\paragraph{The fourth moment.} Expanding the fourth power and using bilinearity, we find that
\bb
&\sum_{v\in\mathbb{F}_2^{2n}}\left(\sum_{x\in C} a_x(-1)^{[x,v]}\right)^4 = \sum_{x,y,z,w\in C} a_x a_y a_z a_w\sum_{v\in\mathbb{F}_2^{2n}}(-1)^{[x + y + z + w,v]}\, .
\ee
For any $u\in\mathbb{F}_2^{2n}$, the inner sum of this form can be evaluated exactly:
\bb
\sum_{v\in\mathbb{F}_2^{2n}}(-1)^{[u,v]} &= \prod_{i=1}^n\left(\sum_{v_i\in\mathbb{F}_2^2}(-1)^{\det(u_i,v_i)}\right)= 4^n\one_{\{u=0\}}\, .
\ee
Indeed, each factor in the product equals four if $u_i=0$; otherwise two of the four terms are $+1$ (those with $v_i=0$ or $v_i=u_i$) and two are $-1$. We have therefore eliminated all quadruples except those satisfying $x+y=z+w$, obtaining
\bb
\sum_{v\in\mathbb{F}_2^{2n}}\left(\sum_{x\in C}a_x(-1)^{[x,v]}\right)^4 = 4^n\sum_{\substack{x,y,z,w\in C\\x+y=z+w}}a_x a_y a_z a_w\, .
\ee
By the uniqueness of the unordered pair established above, the solutions to $x+y=z+w$ are precisely those of the following three forms:
\bb
&x=y\, ,\quad z=w\, ,\\
&x=z\, ,\quad y=w\, ,\\
&x=w\, ,\quad y=z\, .
\ee
Each form contributes $(\sum_{x\in C}a_x^2)^2$ to the sum. We have, however, counted each quadruple with $x=y=z=w$ three times, so we must subtract twice its contribution. We thus obtain the exact identity
\bb
&\sum_{v\in\mathbb{F}_2^{2n}}\left(\sum_{x\in C} a_x(-1)^{[x,v]}\right)^4 = 4^n\left[3\left(\sum_{x\in C}a_x^2\right)^2 - 2\sum_{x\in C}a_x^4\right] \leq 3\cdot 4^n |C|^2\, ,
\label{fourth_moment}
\ee
where in the last step we used $|a_x|\leq 1$.

\paragraph{Applying H\"older's inequality.} Returning to the sum in~\eqref{sign_bound}, we use~\eqref{parity_identity} to rewrite it as
\bb
\sum_{\substack{y,z\in C\\y\neq z}}c_{yz}\,2^{-d(y,z)}(-1)^{[y,z]}\sum_{x\in C\setminus\{y,z\}}a_x(-1)^{[x,y+z]}\, .
\ee
In order to use~\eqref{fourth_moment}, we extend the inner sum to all of $C$. Since for each pair we add only two terms, the error in absolute value is at most $2\sum_{y\neq z}2^{-d(y,z)}\leq 2|C|$ by~\eqref{distance_zero}. Using also $|c_{yz}|\leq1$, we deduce that
\bb
&\Bigg|\sum_{\substack{x,y,z\in C\\\text{distinct}}}a_x c_{yz}\,2^{-d(y,z)}(-1)^{r(x,y,z)}\Bigg|\\
&\qquad \leq 2|C| + \sum_{\substack{y,z\in C\\y\neq z}}2^{-d(y,z)}\left|\sum_{x\in C}a_x(-1)^{[x,y+z]}\right|\\
&\qquad \leq 2|C| + \Bigg(\sum_{\substack{y,z\in C\\y\neq z}}2^{-4d(y,z)/3}\Bigg)^{3/4}\times \Big(g\sum_{\substack{y,z\in C\\y\neq z}}\Bigg(\sum_{x\in C}a_x(-1)^{[x,y+z]}\Bigg)^4\Bigg)^{1/4}\, ,
\ee
where in the last step we applied H\"older's inequality. We have already bounded the first factor in~\eqref{holder_distance}. To bound the second, recall that each nonzero vector $v=y+z$ can arise from at most two ordered pairs. Thus, by~\eqref{fourth_moment},
\bb
&\sum_{\substack{y,z\in C\\y\neq z}}\left(\sum_{x\in C}a_x(-1)^{[x,y+z]}\right)^4\leq 2\sum_{v\in\mathbb{F}_2^{2n}}\left(\sum_{x\in C}a_x(-1)^{[x,v]}\right)^4 \leq 6\cdot 4^n|C|^2\, .
\ee
Putting everything together, we obtain
\bb
\Bigg|\sum_{\substack{x,y,z\in C\\\text{distinct}}}a_x c_{yz}\,2^{-d(y,z)}(-1)^{r(x,y,z)}\Bigg|&\leq 2|C| + \left[2\left(1 + 2^{-4/3}\right)^n\right]^{3/4}\left(6\cdot 4^n|C|^2\right)^{1/4}\\
&\leq 4(3/2)^n+2^{3/4}24^{1/4}\lambda^n\leq 10\lambda^n\, ,
\ee
where we used the box bound~\eqref{elias_bound}, together with $3/2<\lambda$ and $4+2^{3/4}24^{1/4}<10$.
\end{proof}

The crucial inequality is $\lambda\simeq 2.225 < (3/2)^2$.

\subsection{A polynomial with non-negative coefficients}\label{sec:polynomial}

Suppose now, by way of contradiction, that Theorem~\ref{main_thm} is false. In view of~\eqref{elias_bound}, there must exist a sequence of trifferent codes $C$ of lengths $n\to\infty$ such that
\bb
\ln|C| - n\ln(3/2) = o(n)\, .
\ee
We will construct a polynomial associated with each of these codes and use the lower bound in~\eqref{centred_distance} to estimate its constant coefficient. At $t=0$ this lower bound may say nothing about the sum over distinct words: the term $|C|(2/3)^n$ may be much smaller than the diagonal contribution, which is one. By choosing $t>0$ we can suppress the diagonal contribution without significantly increasing the upper bound. To this end, we let $t$ tend to zero sufficiently slowly that the discrepancy between $\ln|C|$ and $n\ln(3/2)$ is negligible compared with $nt$. More precisely, choose a sequence of even positive integers $R$ such that
\bb
R\to\infty\, ,\qquad R=o(n)\, ,\qquad \big|\ln|C| - n\ln(3/2)\big|=o(R)\, ,
\label{scale}
\ee
and set $t=R/n$. Such a choice is always possible: for instance, we can round
\[
 \sqrt{n\bigl(1+\bigl|\ln|C|-n\ln(3/2)\bigr|\bigr)}
\]
upwards to an even integer. We will eventually use $R$ to specify the degree of a second polynomial. For now the important point is that $nt=R$, whereas $nt^2=o(R)$.

\paragraph{Constructing the polynomial.} Consider the following matrix, with rows and columns indexed by the letters $0,1,2$:
\bb
\eta \coloneqq \begin{pmatrix}0&1&-1\\-1&0&1\\1&-1&0\end{pmatrix}\, .
\ee
We chose this matrix because, for any three distinct letters $a,b,c$, we have $\eta_{ab}\eta_{ac}=-1$. In particular, whenever $x,y,z\in C$ are distinct, there is at least one coordinate $i$ for which $1+\eta_{x_i y_i}\eta_{x_i z_i}=0$. Thus
\bb
\prod_{i=1}^n \big(1 + \eta_{x_i y_i}\eta_{x_i z_i}\big) = 0\, .
\label{trifference_product}
\ee
By expanding this product, we can express the trifference condition as the vanishing of a sum over subsets of $[n]$:
\bb
\sum_{S\subseteq[n]}\left(\prod_{i\in S}\eta_{x_i y_i}\right)\left(\prod_{i\in S}\eta_{x_i z_i}\right)=0\, .
\ee
This suggests introducing a variable $s$ to keep track of the cardinality of $S$, and summing over the words of the code in such a way that the coefficients of the resulting polynomial are non-negative. In order to make use of~\eqref{centred_distance}, we weight each pair $x,y$ by $2^{-d(x,y)}e^{t(d(x,y)-n/2)}$. We thus define
\bb
P(s) \coloneqq \frac{1}{|C|}\sum_{x\in C}\sum_{S\subseteq[n]}s^{|S|}\left(\sum_{y\in C\setminus\{x\}}2^{-d(x,y)}e^{t(d(x,y)-n/2)}\prod_{i\in S}\eta_{x_i y_i}\right)^2\, .
\label{P_def}
\ee
By construction, all coefficients of $P$ are non-negative. On the other hand, by expanding the square and then carrying out the sum over $S$, we obtain a second representation of the same polynomial:
\bb
P(s) &= \frac{1}{|C|}\sum_{x\in C}\sum_{y,z\in C\setminus\{x\}}\frac{e^{t(d(x,y)+d(x,z)-n)}}{2^{d(x,y)+d(x,z)}}\times\sum_{S\subseteq[n]}s^{|S|}\prod_{i\in S}\eta_{x_i y_i}\eta_{x_i z_i}\\
&= \frac{1}{|C|}\sum_{x\in C}\sum_{y,z\in C\setminus\{x\}}e^{t(d(x,y)+d(x,z)-n)}\prod_{i=1}^n\frac{1+s\eta_{x_i y_i}\eta_{x_i z_i}}{2^{\one_{\{x_i\neq y_i\}}+\one_{\{x_i\neq z_i\}}}}\, .
\label{P_product}
\ee
Equation~\eqref{P_def} gives non-negativity of the coefficients, while~\eqref{P_product} allows us to use trifference.

\paragraph{The constant coefficient.} By setting $s=0$ in~\eqref{P_def}, we retain only the contribution of $S=\varnothing$. Applying Jensen's inequality to the average over $x$, we obtain
\bb
P(0) &= \frac{1}{|C|}\sum_{x\in C}\left(\sum_{y\in C\setminus\{x\}}2^{-d(x,y)}e^{t(d(x,y)-n/2)}\right)^2\geq \Big(\frac{1}{|C|}\sum_{\substack{x,y\in C\\x\neq y}}2^{-d(x,y)}e^{t(d(x,y)-n/2)}\Big)^2\, .
\ee
By the lower bound in~\eqref{centred_distance}, and since $\cosh(t/2)\geq 1$, the sum inside the square is at least $|C|(2/3)^n-e^{-R/2}$. Now, by~\eqref{scale}, we have $\ln\big(|C|(2/3)^n\big)=o(R)$, so that $e^{-R/2}$ is negligible compared with $|C|(2/3)^n$. In particular, $\mu-e^{-R/2}>0$ for all sufficiently large $n$, so we may square the lower bound to obtain
\bb
P(0) \geq \left(|C|\left(\frac{2}{3}\right)^n-e^{-R/2}\right)^2 = \exp(o(R))\, .
\label{P_zero}
\ee
In particular, the constant coefficient of $P$ cannot decay exponentially in $R$. Our aim in the remainder of the proof is to show that it does.

\paragraph{The diagonal terms.} We denote by $D(s)$ the contribution to~\eqref{P_product} of the terms with $y=z$. Since $\eta_{ab}^2=\one_{\{a\neq b\}}$, we have
\bb
D(s) \coloneqq \frac{1}{|C|}\sum_{\substack{x,y\in C\\x\neq y}}e^{2t(d(x,y)-n/2)}\left(\frac{1+s}{4}\right)^{d(x,y)}\, .
\label{D_def}
\ee
Notice that $D$ also has non-negative coefficients. Moreover, by~\eqref{trifference_product}, all the off-diagonal terms in~\eqref{P_product} vanish at $s=1$, so that
\bb
P(1)=D(1)\, .
\label{P_D_one}
\ee
We would like to compare the coefficients of $P$ with those of $D$. To understand why this might help, let us first examine the coefficients of $D$. For a pair of words at distance $d(x,y)$, the coefficients of $(1+s)^{d(x,y)}$, once normalised to sum to one, are those of a binomial distribution with mean $d(x,y)/2$. Recall also that, by~\eqref{centred_distance}, we have a bound on the sum of the exponential weights $2^{-d(x,y)}e^{t(d(x,y)-n/2)}$. It is therefore natural to study the coefficients of $D$ relative to degree $n/4$.

More precisely, for a real number $v\geq -4t$ with $v=O(t)$, we claim that
\bb
e^{-nv/4}D(e^v) \leq \exp(o(R))\, .
\label{D_bound}
\ee
Indeed, using $(1+e^v)/2=e^{v/2}\cosh(v/2)$, we can rewrite the left-hand side as
\bb
e^{-nv/4}D(e^v) &= \frac{\cosh(v/2)^{n/2}}{|C|}\sum_{\substack{x,y\in C\\x\neq y}}2^{-d(x,y)}\exp\left[\left(2t+\frac{v}{2}+\ln\cosh(v/2)\right)\left(d(x,y)-\frac{n}{2}\right)\right]\, .
\ee
Since $v\geq-4t$ and $v=O(t)$, the factor $2t+v/2+\ln\cosh(v/2)$ is non-negative, is of order $O(t)$, and lies in $[0,\ln 2]$ for all sufficiently large $n$. We may therefore apply the upper bound in~\eqref{centred_distance}. More explicitly, with $w=2t+v/2+\ln\cosh(v/2)$, the bound is
\begin{equation}\label{D_exact}
 e^{-nv/4}D(e^v)\leq 2\exp\left(n\left(\frac{v^2}{16}+\frac{w^2}{8}\right)\right),
 \qquad 0\leq w\leq\ln 2,
\end{equation}
where we used $\ln\cosh a\leq a^2/2$, which follows by integrating $\tanh a\leq a$ for $a\geq0$. Since $v,w=O(t)$ and $nt^2=o(R)$, this gives~\eqref{D_bound}.

\paragraph{The off-diagonal terms.} To bound $P(s)-D(s)$ for $s>1$ close to one, we apply the signed-triple estimate~\eqref{sign_bound} to the random restrictions of Section~\ref{sec:restriction}.

Write $s=1+2p$ with $p\in[0,1]$. We leave each coordinate free with probability $p$ and otherwise choose one forbidden letter uniformly. For three letters $a,b,c$, the factor that occurs in the product in~\eqref{P_product} is
\bb
\frac{1+(1+2p)\eta_{ab}\eta_{ac}}{2^{\one_{\{a\neq b\}}+\one_{\{a\neq c\}}}}\, .
\label{local_factor}
\ee
We can interpret this as an average over the random choice of whether the coordinate is free. In a non-free coordinate we take $3/2$ times the indicator that all three letters survive, whereas in a free coordinate we take $2^{-\one_{\{b\neq c\}}}(-1)^{\one_{\{|\{a,b,c\}|=3\}}}$. To check this assertion, we only need to go through the possible equality patterns among the three letters. The following table gives the factor~\eqref{local_factor} alongside its two contributions to the average (before multiplication by the probabilities $1-p$ and $p$):
\begin{center}
\begin{tabular}{lccc}
\toprule
Equality pattern & Non-free & Free & Average \\
\midrule
$a=b=c$ & $1$ & $1$ & $1$ \\
$b=c\neq a$ & $1/2$ & $1$ & $(1+p)/2$ \\
$a=b\neq c$ or $a=c\neq b$ & $1/2$ & $1/2$ & $1/2$ \\
All distinct & $0$ & $-1/2$ & $-p/2$ \\
\bottomrule
\end{tabular}
\end{center}
For example, if the letters are all distinct, they cannot all survive in a non-free coordinate, whereas $\eta_{ab}\eta_{ac}=-1$ and $b\neq c$. Both the factor in~\eqref{local_factor} and the corresponding average are therefore equal to $-p/2$.

By independence across coordinates, we can now rewrite the product in~\eqref{P_product} as an expectation. For the terms with $x,y,z$ all distinct, this gives the identity
\bb
P(1+2p)-D(1+2p) &= \EE\Bigg[\frac{(3/2)^{n-|I|}}{|C|}\sum_{\substack{x,y,z\in C\text{ survive}\\x,y,z\text{ distinct}}}e^{t(d(x,y)+d(x,z)-n)}\times 2^{-d(y_I,z_I)}(-1)^{r(x_I,y_I,z_I)}\vphantom{\sum_{x,y,z}}\Bigg].
\label{offdiag_expectation}
\ee
Here $x_I,y_I,z_I$ denote the projections of the original words onto the free coordinates. If fewer than three words survive, the sum is empty; otherwise, their projections form a trifferent code of length $|I|$, and each projected word identifies its original word uniquely. We can therefore use~\eqref{sign_bound} on this projected code, provided that we can account for the additional weight $e^{t(d(x,y)+d(x,z)-n)}$.

The only difficulty is that this weight does not have the form $a_xc_{yz}$ required in~\eqref{sign_bound} --- in general, it couples $x$ to both $y$ and $z$. However, it can be expanded as a sum of terms of precisely that form. Indeed,
\bb
e^{td(x,y)} &= \prod_{i=1}^n\left(1+(e^t-1)\one_{\{x_i\neq y_i\}}\right)= \prod_{i=1}^n\left(1+(e^t-1)\sum_{a=0}^2\one_{\{x_i=a\}}\one_{\{y_i\neq a\}}\right)\, .
\label{weight_expansion}
\ee
We use the same expansion for $e^{td(x,z)}$. By expanding both products, we obtain a non-negative linear combination of products of indicators, each of which factors into a function of $x$ alone and a function of $(y,z)$ alone. Both functions have absolute value at most one, as required. Moreover, the sum of all the scalar coefficients in the expansion is
\bb
\big(1+3(e^t-1)\big)^{2n} \leq e^{6nt}=e^{6R}\, ,
\ee
where we used $1+3(e^t-1)\leq e^{3t}$ for $t\geq0$. The additional factor $e^{-nt}$ in the weight of~\eqref{offdiag_expectation} reduces this coefficient sum to at most $e^{5nt}$. Thus, for each fixed realisation of the random selection, we can apply~\eqref{sign_bound} term by term to bound the absolute value of the sum inside the expectation by $10e^{5R}\lambda^{|I|}$.

Taking the expectation and using the binomial distribution of $|I|$, we deduce that
\bb
|P(1+2p)-D(1+2p)| &\leq 10e^{5R}\frac{(3/2)^n}{|C|}\EE\left[\left(\frac{2\lambda}{3}\right)^{|I|}\right]= 10e^{5R}\frac{(3/2)^n}{|C|}\left(1+\left(\frac{2\lambda}{3}-1\right)p\right)^n\, .
\label{offdiag_p}
\ee
We can now see why the strict inequality $\lambda<(3/2)^2$ matters. Setting $p=(e^u-1)/2$, we obtain, for $u\geq0$ sufficiently small,
\bb
\ln\left(1+\left(\frac{2\lambda}{3}-1\right)\frac{e^u-1}{2}\right) = \left(\frac{\lambda}{3}-\frac12\right)u + O(u^2)\, .
\ee
The coefficient of $u$ is strictly less than $1/4$. Hence there is a constant $c_0>0$, independent of the code, such that the left-hand side is at most $(1/4-c_0)u$ for all sufficiently small $u\geq0$. Using also~\eqref{scale}, we conclude from~\eqref{offdiag_p} that
\bb
e^{-nu/4}|P(e^u)-D(e^u)| \leq \exp(5R+o(R)-c_0nu)\, .
\label{offdiag_bound}
\ee
Notice the common normalisation in~\eqref{D_bound} and~\eqref{offdiag_bound}: multiplying a polynomial evaluated at $e^u$ by $e^{-nu/4}$ amounts to weighting its coefficient of degree $j$ by $e^{u(j-n/4)}$. If $u$ is a sufficiently large constant multiple of $t=R/n$, then the bound~\eqref{offdiag_bound} is exponentially small in $R$. In the next step we will use this observation to control the coefficients of $P$ near degree zero.

\subsection{A polynomial test for the constant coefficient}\label{sec:test}

We have shown that $P(0)$ cannot be exponentially small in $R$. To obtain a contradiction, we would like to isolate this coefficient, or at least bound it from above, using the evaluations of $P-D$ and $D$ that we have just controlled. To do so, we construct a polynomial $Q$ and use it to weight the coefficients of $P$.

Let $L>2$ be a fixed constant, to be chosen sufficiently large that
\bb
c_0L>5+\ln 8\, ,\qquad 8e^{-L/4}<1\, .
\label{L_choice}
\ee
We will evaluate $Q$ at $e^{L(j/n-1/4)}$ when weighting the coefficient of degree $j$. In particular, for $j=0$ this argument is $e^{-L/4}$, which is close to zero, whereas for $j=n/4$ it is one. We want $Q$ to be non-negative on the positive real axis, close to one at $e^{-L/4}$, and small in the region of one. We also need its non-constant monomials to be of sufficiently high degree, so that their contributions can be estimated using~\eqref{offdiag_bound}. These requirements suggest a polynomial with a zero of high order at $1$ and a flat Taylor expansion at $0$. The factor $(1-z)^R$ enforces the first condition, and the degree-$(R-1)$ Taylor polynomial of $(1-z)^{-R}$ cancels the first $R-1$ non-constant terms. The parity of $R$ will ensure non-negativity on the entire positive real axis.

\begin{lemma}[Polynomial test]\label{lem:test}
Let $R$ be a positive even integer and $L>2$. Define
\bb
Q(z) \coloneqq (1-z)^R\sum_{i=0}^{R-1}\binom{R+i-1}{i}z^i\, .
\label{Q_def}
\ee
Then $Q(0)=1$, $Q(1)=0$, $Q(z)+Q(1-z)=1$, and $Q(z)\geq0$ for $z\geq0$, with $Q(z)\leq1$ for $0\leq z\leq1$. The non-constant monomials have degrees in $[R,2R-1]$, and the sum of the absolute values of their coefficients is at most $8^R$. Finally, for every $z>0$,
\[
 Q(z)\leq (16/27)^{2R/L}z^{-4R/L}+(16/27)^R z^{4R}.
\]
\end{lemma}

\begin{proof}
For $z\in[0,1]$, $Q(z)$ is the probability that in a sequence of independent Bernoulli trials of success probability $z$, we observe $R$ failures before we observe $R$ successes. Indeed, if there are $i<R$ successes before the $R$-th failure, then the preceding $R+i-1$ trials contain exactly $i$ successes. Summing over $i$ gives precisely~\eqref{Q_def}. In particular, $0\leq Q(z)\leq 1$ for $z\in[0,1]$. By interchanging successes and failures, we also obtain
\bb
Q(z)+Q(1-z)=1\, .
\label{Q_symmetry}
\ee
Since this is an equality of polynomials on an interval, it holds for every $z\in\mathbb{R}$. Moreover, since we chose $R$ to be even, $Q(z)\geq0$ for every $z\geq0$, as can be seen directly from~\eqref{Q_def}.

By~\eqref{Q_symmetry}, we can write the non-constant part of $Q$ as
\bb
1-Q(z)=z^R\sum_{i=0}^{R-1}\binom{R+i-1}{i}(1-z)^i\, .
\label{Q_expansion}
\ee
Thus $Q$ has constant coefficient one, and all its non-constant monomials have degrees between $R$ and $2R-1$. In addition, the sum of the absolute values of the coefficients of $1-Q$ is at most
\bb
\sum_{i=0}^{R-1}\binom{R+i-1}{i}2^i \leq 2^{R-1}\binom{2R-1}{R} \leq 8^R\, ,
\label{Q_coefficients}
\ee
where we used the binomial theorem for the coefficient sum of $(1-z)^i$. For $0<z\leq1$, using~\eqref{Q_def} and $z^i\leq1$, we have
\bb
z^{2R}Q(z) \leq \big(4z^2(1-z)\big)^R \leq (16/27)^R\, ,
\ee
where we used $\max_{0\leq z\leq1}4z^2(1-z)=16/27$. Since $Q(z)\leq1$ in this interval and $L>2$, it follows that
\bb
z^{4R/L}Q(z)=\big(z^{2R}Q(z)\big)^{2/L}Q(z)^{1-2/L} \leq (16/27)^{2R/L}\, .
\ee
Similarly, for $z\geq1$ we can use $z^i\leq z^R$ and the evenness of $R$ in~\eqref{Q_def} to obtain
\bb
z^{-4R}Q(z) \leq \big(4z^{-2}(1-1/z)\big)^R \leq (16/27)^R\, .
\ee
The last inequality follows from the same maximisation as above, with $1/z$ in place of $z$. We have therefore proved that for every $z>0$,
\bb
Q(z) \leq (16/27)^{2R/L}z^{-4R/L}+(16/27)^Rz^{4R}\, .
\label{Q_upper}
\ee
And this concludes the proof.
\end{proof}

Since $e^{-L/4}<1$, Lemma~\ref{lem:test} gives
\bb
\big|1-Q(e^{-L/4})\big|\leq 8^Re^{-LR/4}\to0\, ,
\label{Q_at_zero}
\ee
by the choice of $L$.

For a polynomial $G(s)$ of degree at most $n$, we write $[s^j]G(s)$ for its coefficient of degree $j$. Define the linear functional
\bb
\mathcal{Q}(G) \coloneqq \sum_{j=0}^n [s^j]G(s)\,Q\left(e^{L(j/n-1/4)}\right)\, .
\label{functional_def}
\ee
Because the coefficients of $P$ and the values of $Q$ on the positive real axis are all non-negative, we can drop every term except the one with $j=0$, obtaining
\bb
P(0)\,Q(e^{-L/4}) \leq \mathcal{Q}(P)=\mathcal{Q}(D)+\mathcal{Q}(P-D)\, .
\label{final_decomposition}
\ee
In view of~\eqref{P_zero} and~\eqref{Q_at_zero}, we will have reached a contradiction if we can show that both $\mathcal{Q}(D)$ and $|\mathcal{Q}(P-D)|$ are exponentially small in $R$.

\paragraph{The off-diagonal contribution.} To relate~\eqref{functional_def} to our estimates on evaluations of polynomials, observe that for any real $k$,
\bb
\sum_{j=0}^n[s^j]G(s)e^{Lk(j/n-1/4)}=e^{-Lk/4}G(e^{Lk/n})\, .
\label{evaluation_identity}
\ee
Thus a monomial of degree $k$ in $Q$ corresponds to an evaluation of $G$ at $e^{Lk/n}$, with exactly the normalisation appearing in~\eqref{offdiag_bound}. The constant monomial in $Q$ gives $P(1)-D(1)=0$ by~\eqref{P_D_one}. All other monomials have degrees $R\leq k\leq 2R-1$. For these degrees $u=Lk/n$ lies between $Lt$ and $2Lt$, so it tends to zero and $nu\geq LR$. By~\eqref{offdiag_bound}, for all these monomials we have the uniform estimate
\bb
\left|e^{-Lk/4}(P(e^{Lk/n})-D(e^{Lk/n}))\right| \leq \exp((5-c_0L)R+o(R))\, .
\ee
By expanding $Q$ in~\eqref{functional_def}, applying~\eqref{evaluation_identity} to each monomial, and using the bound~\eqref{Q_coefficients} on the sum of the absolute values of the coefficients, we conclude that
\bb
|\mathcal{Q}(P-D)| \leq \exp\big((5+\ln 8-c_0L)R+o(R)\big)\, .
\label{offdiag_functional}
\ee
By~\eqref{L_choice}, this is exponentially small in $R$.

\paragraph{The diagonal contribution.} In this case the coefficients of $D$ are non-negative, so we apply the upper bound~\eqref{Q_upper} from Lemma~\ref{lem:test}. The exponents in this estimate are useful because, after substituting $z=e^{L(j/n-1/4)}$, both terms correspond to evaluations of $D$ that we have already bounded. Applying the bound term by term in~\eqref{functional_def} and using~\eqref{evaluation_identity} with $k=-4R/L$ and $k=4R$, we obtain
\bb
\mathcal{Q}(D) &\leq (16/27)^{2R/L}e^{R}D(e^{-4t})\\
&\qquad + (16/27)^Re^{-LR}D(e^{4Lt})\\
&\leq (16/27)^{2R/L}\exp(o(R))\, ,
\label{diag_functional}
\ee
where in the last step we used~\eqref{D_bound} at $v=-4t$ and $v=4Lt$. Since $16/27<1$, this is also exponentially small in $R$.

Combining~\eqref{final_decomposition}, \eqref{offdiag_functional}, and~\eqref{diag_functional}, we finally obtain
\bb
P(0)Q(e^{-L/4}) &\leq \exp\big((5+\ln 8-c_0L)R+o(R)\big)\\
&\qquad + (16/27)^{2R/L}\exp(o(R))\, .
\ee
The right-hand side decays exponentially in $R$ because $L$ satisfies~\eqref{L_choice} and $16/27<1$. On the other hand, by~\eqref{Q_at_zero} we have $Q(e^{-L/4})\to1$, whereas by~\eqref{P_zero} the constant coefficient $P(0)$ cannot decay exponentially in $R$. This is the desired contradiction.
\hfill\(\square\)

\section{An explicit exponential bound}\label{sec:explicit}

For the proof of Theorem~\ref{thm:explicit}, we choose $R$ proportional to $n$ and use the exact estimates of the preceding section.

Suppose that there exist arbitrarily large $n$ and trifferent codes $C$ with
\[
 \mu=|C|(2/3)^n\geq e^{-\delta n},\qquad \delta=10^{-10}.
\]
Set
\[
 L=1000,\qquad \tau=2\cdot10^{-7},\qquad R=2\left\lfloor\frac{\tau n}{2}\right\rfloor,\qquad t=R/n.
\]
In particular, $t\leq\tau$ and $t\to\tau$ as $n\to\infty$. We use the definitions~\eqref{P_def}, \eqref{D_def}, \eqref{Q_def} and~\eqref{functional_def} with these parameters.

\paragraph{The constant coefficient.} Since $t=R/n\to\tau$ and $\tau/2>\delta$, we have $e^{-R/2}\leq\mu/2$ for all sufficiently large $n$. The argument leading to~\eqref{P_zero}, before using the asymptotic choice of $R$, then gives
\[
 P(0)\geq(\mu-e^{-R/2})^2\geq\tfrac14e^{-2\delta n}
\]
for all sufficiently large $n$. Also, by~\eqref{Q_coefficients}, $|1-Q(e^{-L/4})|\leq(8e^{-L/4})^R\to0$. Consequently,
\begin{equation}\label{explicit:lower}
 P(0)Q(e^{-L/4})\geq\tfrac18e^{-2\delta n}.
\end{equation}

\paragraph{The off-diagonal contribution.} Write $a=\lambda/3-1/2$, where $\lambda$ is given by~\eqref{lambda}. We have $0<a<0.242$. Indeed, $2^{-4/3}<397/1000$ follows by cubing, and $9(1397/1000)^3<(2226/1000)^4$ gives $\lambda<2.226$.
For $u\geq0$,
\begin{equation}\label{explicit:mgf}
 \ln(1+a(e^u-1))\leq au+u^2/8.
\end{equation}
To see this, the function on the left has value zero and derivative $a$ at zero, and its second derivative is $q(1-q)\leq 1/4$, where $q=ae^u/(1-a+ae^u)$. Hence for $0\leq u\leq 2L\tau=0.0004$,
\[
 \ln(1+a(e^u-1))-u/4\leq -0.0079u.
\]
Applying~\eqref{offdiag_p} with $p=(e^u-1)/2$ therefore gives
\[
 e^{-nu/4}|P(e^u)-D(e^u)|\leq 10\exp(\delta n+5R-0.0079nu).
\]
As in the derivation of~\eqref{offdiag_functional}, the constant monomial of $Q$ contributes zero, while its other monomials have degrees $R\leq k\leq2R-1$. For $u=Lk/n$ we have $nu\geq LR$. Summing their contributions using~\eqref{Q_coefficients}, we obtain
\[
 |\mathcal Q(P-D)|\leq 10\exp\big(\delta n+(5+\ln8-7.9)R\big).
\]
Since $\ln8<2.1$ and $R/n\to\tau$, the upper exponential rate (in natural logarithms) of this quantity is at most
\[
 \delta-0.8\tau<-2\delta.
\]

\paragraph{The diagonal contribution.} Put $\beta=\ln(27/16)$. The inequality $\ln x\geq2(x-1)/(x+1)$ for $x\geq1$ follows by differentiation, and gives $\beta\geq22/43$. By~\eqref{Q_upper} and~\eqref{evaluation_identity},
\begin{equation}\label{explicit:diagonal}
 \mathcal Q(D)\leq e^{-2\beta R/L}e^R D(e^{-4t})+e^{-\beta R}e^{-LR}D(e^{4Lt}).
\end{equation}
We apply~\eqref{D_exact} to the two terms. For $v=-4t$, the corresponding $w$ is $\ln\cosh(2t)\leq2t^2$. Thus
\[
 \frac{v^2}{16}+\frac{w^2}{8}\leq t^2+\frac{t^4}{2}<5\cdot10^{-14}.
\]
For $v=4Lt$ we have $v\leq0.0008$ and
\[
 0\leq w=2t+v/2+\ln\cosh(v/2)\leq2\tau+v/2+v^2/8<0.000401.
\]
In particular both choices of $w$ lie in $[0,\ln2]$, and in the latter case $v^2/16+w^2/8<7\cdot10^{-8}$. Substituting these estimates into~\eqref{explicit:diagonal}, we find that the two terms on its right have upper exponential rates at most
\[
 -\frac{2\beta\tau}{L}+5\cdot10^{-14}
 \quad\text{and}\quad
 -\beta\tau+7\cdot10^{-8},
\]
respectively. Both are strictly smaller than $-2\delta$: for the first, using $\beta\geq22/43$ gives the exact comparison
\[
 -\frac{2\beta\tau}{L}+5\cdot10^{-14}
 \leq -\frac{44}{43}\,2\cdot10^{-10}+5\cdot10^{-14}
 < -2\cdot10^{-10}.
\]
The last inequality follows from $5\cdot10^{-14}< (2/43)\cdot10^{-10}$. For the second exponent, $\beta>1/2$ gives the upper bound $-3\cdot10^{-8}$.

Finally, the inequality~\eqref{final_decomposition} implies that the lower bound in~\eqref{explicit:lower} is at most $\mathcal Q(D)+|\mathcal Q(P-D)|$. We have just shown that the latter quantity is $o(e^{-2\delta n})$ along the assumed sequence of codes. This contradiction proves Theorem~\ref{thm:explicit}.\hfill\(\square\)

\section*{Acknowledgements}
The authors thank Ugo Vaccaro for useful discussions.

\end{document}